\documentclass[final,3p,times,authoryear,nopreprintline]{elsarticle}
\usepackage{amsmath,amssymb,amsthm,booktabs,microtype}
\usepackage[hidelinks]{hyperref}
\hypersetup{pdfauthor={Zhaohui Li},pdftitle={On the validity of geodesic Matern covariance functions on positive definite matrices}}
\newtheorem{theorem}{Theorem}
\newtheorem{proposition}{Proposition}
\newtheorem{lemma}{Lemma}
\newcommand{\SPD}{\mathcal{P}}
\newcommand{\SSPD}{\mathcal{P}^{1}}
\newcommand{\RR}{\mathbb{R}}
\newcommand{\HH}{\mathbb{H}}
\newcommand{\I}{I}
\DeclareMathOperator{\tr}{tr}
\DeclareMathOperator{\diag}{diag}
\DeclareMathOperator{\arsinh}{arsinh}

\begin{document}
\begin{frontmatter}
\title{On the validity of geodesic Mat\'ern covariance functions \mbox{on positive definite matrices}}
\author{Zhaohui Li}
\ead{lizh@amss.ac.cn}
\address{State Key Laboratory of Mathematical Sciences (SKLMS), Academy of Mathematics and Systems Science, Chinese Academy of Sciences, Beijing 100190, China}
\begin{abstract}
Gaussian and Mat\'ern kernels are standard covariance functions for Gaussian processes on Euclidean spaces. Replacing Euclidean distance by geodesic distance on a manifold can destroy positive definiteness even for the Gaussian kernel. We study the corresponding Mat\'ern construction on positive definite matrices with the affine-invariant distance. For each matrix order $d\ge2$ and each smoothness $\nu>0$, there is a finite set of matrices whose Gram matrix is indefinite at all sufficiently large length-scales. In order two, each fixed $\nu$ admits all sufficiently short length-scales. At fixed smoothness and length-scale, the kernel ceases to define a covariance in all sufficiently high orders.
\end{abstract}
\end{frontmatter}
\thispagestyle{plain}

\section{Introduction}

Positive definite kernels are used in spatial prediction, Gaussian process regression and kernel methods. For a Gaussian process, positive definiteness ensures that every linear combination of observations has nonnegative variance. In Euclidean space, Bochner's theorem characterizes continuous stationary covariance functions as Fourier transforms of finite nonnegative measures \citep[Theorem~4.1]{RasmussenWilliams2006}. The Gaussian and Mat\'ern kernels are familiar examples. The Mat\'ern family allows the smoothness of the process and its correlation length to be chosen separately \citep{Porcu2024}.

On a manifold, a natural construction is to retain the Euclidean covariance profile and evaluate it at the geodesic distance. If the distance admits an isometric embedding into Euclidean space, the covariance on the image yields a valid kernel on the manifold. For the Gaussian profile, validity at every length-scale is equivalent to a distance-preserving embedding into a Hilbert space \citep{Schoenberg1938,Jayasumana2013}. On a complete Riemannian manifold with its geodesic distance, this requires the manifold to be isometric to a Euclidean space \citep{Feragen2015}. For the Mat\'ern profile, smoothness also plays a role. On spheres with great-circle distance, for instance, the allowable smoothness parameters are exactly $0<\nu\le1/2$ \citep[Example~2]{Gneiting2013}.

We consider Gaussian processes whose inputs are symmetric positive definite matrices, such as the covariance descriptors used in image analysis \citep{Jayasumana2013}. The affine-invariant distance on these matrices is unchanged by a common invertible change of coordinates. For the exponential kernel, \citet[Fig.~5(a)]{Feragen2015} reported a negative Gram eigenvalue on a sample of matrices of order three. We classify the Mat\'ern smoothness parameters that permit every length-scale. In order two, fixing the determinant at one permits smoothness up to one half. When the determinant can vary, every smoothness has a finite design that fails at all sufficiently large length-scales. We also bound the admissible length-scales as a function of matrix order. For smoothness at least one, four matrices suffice for failure even when their eigenvalues are confined to an arbitrarily narrow interval.

\section{Positive definiteness at all length-scales}

Let $\SPD_d$ be the cone of real symmetric positive definite matrices of order $d$, and let $\SSPD_d=\{A\in\SPD_d:\det A=1\}$. Write $D$ for the affine-invariant distance and $M_\nu$ for the Mat\'ern correlation function,
\begin{equation}\label{eq:model}
 D(A,B)=\|\log(A^{-1/2}BA^{-1/2})\|_F,\qquad
 M_\nu(r)=\frac{2^{1-\nu}}{\Gamma(\nu)}r^\nu K_\nu(r),\qquad
 k_{\nu,\ell}(A,B)=M_\nu\bigl(aD(A,B)\bigr),
\end{equation}
where $a=\sqrt{2\nu}/\ell$, $\nu,\ell>0$, $K_\nu$ is the modified Bessel function of the second kind and $M_\nu(0)=1$. A kernel is positive definite on an input space if its Gram matrix is positive semidefinite on every finite design in that space.

\begin{theorem}\label{thm:all}
The smoothness parameters for which $k_{\nu,\ell}$ is positive definite at every $\ell>0$ are given below.
\begin{center}
\normalfont\begin{tabular}{lccc}
\toprule
Input space & $d=1$ & $d=2$ & $d\ge3$ \\
\midrule
Full cone $\SPD_d$ & $(0,\infty)$ & $\varnothing$ & $\varnothing$ \\
Determinant-one space $\SSPD_d$ & $(0,\infty)$ & $(0,1/2]$ & $\varnothing$ \\
\bottomrule
\end{tabular}
\end{center}
For each excluded $\nu$, there is a finite set of matrices in the given space on which the Gram matrix is indefinite for all sufficiently large $\ell$.
\end{theorem}

Two properties of the affine-invariant distance explain the distinction in the table. First, write $A=e^{s/\sqrt d}C$, with $s=\log\det(A)/\sqrt d$ and $C\in\SSPD_d$. The squared distance is the sum of the squared log-eigenvalues of $A^{-1}B$. The log-eigenvalues of $C^{-1}C'$ sum to zero, so
\begin{equation}\label{eq:product}
 D(e^{s/\sqrt d}C,e^{t/\sqrt d}C')^2=(s-t)^2+D(C,C')^2.
\end{equation}
Second, $\SSPD_2$ is the hyperbolic plane $\HH^2$ with distance $\sqrt2\,d_H$, where $d_H$ has curvature $-1$. Indeed, the upper unit hyperboloid $x_0^2-x_1^2-x_2^2=1$, $x_0>0$, parametrizes $\SSPD_2$ by
\[
 C(x)=\begin{pmatrix}x_0+x_1&x_2\\x_2&x_0-x_1\end{pmatrix}.
\]
Since $\tr(C(x)^{-1}C(y))/2=x_0y_0-x_1y_1-x_2y_2=\cosh d_H(x,y)$, the eigenvalues of $C(x)^{-1}C(y)$ are $e^{\pm d_H(x,y)}$.

A function $h$ on pairs of points is conditionally negative definite if $\sum_{ij}v_i v_j h(x_i,x_j)\le0$ for every finite set of points and all real weights with $\sum_i v_i=0$. For a nonnegative symmetric $h$ vanishing on the diagonal, this property is equivalent to positive definiteness of $e^{-th}$ for every $t>0$, and it is inherited by $h^\alpha$ for $0<\alpha<1$ \citep{Schoenberg1938}. The following lemma describes the effect of the log-determinant coordinate in \eqref{eq:product}.

\begin{lemma}\label{lem:product}
Equip $\RR\times Y$ with the product distance $D_*((s,x),(t,y))=((s-t)^2+\delta(x,y)^2)^{1/2}$, where $(Y,\delta)$ is a metric space. If $D_*^p$ is conditionally negative definite for some $0<p<1$, then $\delta^{p+1}$ is conditionally negative definite on $Y$.
\end{lemma}
\begin{proof}
Fix points $x_i\in Y$ and weights $v_i$ summing to zero. Put $r_{ij}=\delta(x_i,x_j)$ and $F(u)=\sum_{ij}v_iv_j(u^2+r_{ij}^2)^{p/2}$. Repeat these weighted points at equally spaced locations in $[0,T]$. The conditional inequality for the product points, multiplied by the squared mesh width and divided by $T$, gives in the Riemann limit
\[
 \frac1T\int_0^T\!\int_0^T F(s-t)\,ds\,dt
 =\int_{-T}^T(1-|u|/T)F(u)\,du\le0 .
\]
The zero sum allows us to subtract $|u|^p$ from each $(u^2+r_{ij}^2)^{p/2}$. Each difference is integrable since it is $O(|u|^{p-2})$ at infinity. For $r>0$ the substitution $u=rv$ gives
\[
 \int_{\RR}\bigl[(u^2+r^2)^{p/2}-|u|^p\bigr]\,du=J_p r^{p+1},
 \qquad J_p=\int_{\RR}\bigl[(v^2+1)^{p/2}-|v|^p\bigr]\,dv>0.
\]
The identity holds at $r=0$ as well. Letting $T\to\infty$ by dominated convergence gives $J_p\sum_{ij}v_iv_j r_{ij}^{p+1}\le0$.
\end{proof}

\begin{proof}[Proof of Theorem~\ref{thm:all}]
For fixed $r\ge0$ and $p_\nu=\min(2\nu,2)$, the Bessel expansions at zero \citep[Ch.~10]{Olver2010} give
\begin{equation}\label{eq:local}
 \lim_{a\downarrow0}\frac{1-M_\nu(ar)}{b_\nu(a)}=\gamma_\nu r^{p_\nu},\qquad
 b_\nu(a)=
 \begin{cases}
 a^{p_\nu},&\nu\ne1,\\
 a^2\log(1/a),&\nu=1,
 \end{cases}
 \qquad \gamma_\nu>0.
\end{equation}
If $D^{p_\nu}$ violates conditional negative definiteness, choose points $A_i$ and zero-sum weights with $Q=\sum_{ij}v_i v_jD(A_i,A_j)^{p_\nu}>0$. The constant term in the Gram quadratic form cancels. Dividing by $b_\nu(a)$, the form converges to $-\gamma_\nu Q<0$. This single design therefore fails for all sufficiently large $\ell$.

In order one, logarithms give the Euclidean Mat\'ern kernel and $\SSPD_1$ is a singleton. On $\HH^2$, $d_H^q$ is conditionally negative definite exactly for $0<q\le1$ \citep[Theorem~4.1]{Istas2005}. Hence \eqref{eq:local} excludes $\nu>1/2$ on $\SSPD_2$. At $\nu=1/2$, $M_{1/2}(r)=e^{-r}$ gives a covariance at every scale. For $0<\nu<1/2$, the Bessel integral for $K_{-\nu}=K_\nu$ expresses $M_\nu(r)$ as a positive constant times $\int_1^\infty e^{-ru}(u^2-1)^{-\nu-1/2}\,du$ \citep[Sec.~10.32]{Olver2010}. This positive mixture of exponential covariances is again positive definite.

On $\SPD_2$, conditional negative definiteness of any positive power of $D$ would imply the same property for some $D^p$ with $0<p<1$. By \eqref{eq:product} and Lemma~\ref{lem:product}, $d_H^{p+1}$ would then be conditionally negative definite, contradicting the hyperbolic result. Appending an identity block embeds $\SPD_2$ isometrically in every $\SPD_d$ with $d>2$. The same product also occurs in $\SSPD_3$ under the map
\[
 (s,C)\longmapsto\diag(e^{s/\sqrt6}C,e^{-2s/\sqrt6}),\qquad C\in\SSPD_2 .
\]
For two such matrices, the log-eigenvalues are $\mu_1+h,\mu_2+h,-2h$, where $\mu_1,\mu_2$ are the shape log-eigenvalues, $\mu_1+\mu_2=0$, and $h=(t-s)/\sqrt6$. Their squares sum to $D(C,C')^2+(s-t)^2$. Appending an identity block covers all higher determinant-one spaces, and \eqref{eq:local} completes the proof.
\end{proof}

For $d\ge3$, the exclusion of all positive distance powers on $\SSPD_d$ also follows from \citet[Corollary~5.4]{Faraut1974}. The group $\mathrm{SL}(d,\RR)$ has property~(T), which forces continuous invariant conditionally negative definite functions vanishing on the diagonal to be bounded on its quotient by $\mathrm{SO}(d)$. Each positive power of $D$ is unbounded there.

\section{Admissible length-scales on the full cone}

Let $\mathcal L_d(\nu)=\{\ell>0:k_{\nu,\ell}\text{ is positive definite on }\SPD_d\}$. The block embedding used above gives $\mathcal L_{d+1}(\nu)\subseteq\mathcal L_d(\nu)$. The next result shows that the inclusion can be strict.

\begin{theorem}\label{thm:fixed}
For $d\ge2$, $\mathcal L_d(\nu)$ is either empty or an interval $(0,L_d(\nu)]$. In order two this interval is nonempty for each $\nu>0$. Moreover,
\begin{equation}\label{eq:bounds}
 \sqrt2\le L_2(1/2)\le2\sqrt2,\qquad
 \ell\in\mathcal L_d(\nu)\quad\Longrightarrow\quad
 \ell\le\frac{8\sqrt\nu}{d-2}\quad(d\ge3).
\end{equation}
In particular, $\exp[-D(A,B)]$ is positive definite on $\SPD_2$ and fails to be positive definite on $\SPD_d$ for every $d\ge8$.
\end{theorem}

\begin{proof}
We first reduce the covariance on the full cone to a family of covariances on $\SSPD_d$. Write $r=D(C,C')$ and $u=s-t$ in \eqref{eq:product}. Fourier transformation in $u$ gives
\begin{equation}\label{eq:fourier}
 \int_{\RR}e^{-i\xi u}M_\nu\bigl(a\sqrt{u^2+r^2}\bigr)\,du
 =w_a(\xi)M_{\nu+1/2}\bigl(\sqrt{a^2+\xi^2}\,r\bigr),
\end{equation}
where $w_a(\xi)=2\sqrt\pi\,\Gamma(\nu+1/2)(1+\xi^2/a^2)^{-\nu-1/2}/(a\Gamma(\nu))$ is positive and integrable. To obtain \eqref{eq:fourier}, insert $M_\nu(z)=\Gamma(\nu)^{-1}\int_0^\infty t^{\nu-1}e^{-t-z^2/(4t)}\,dt$ and evaluate the Gaussian Fourier integral.

For fixed shapes $C_i$ and complex weights $v_i$, form $H(u)=\sum_{ij}\bar v_i v_j M_\nu(a\sqrt{u^2+D(C_i,C_j)^2})$. If the product kernel is positive definite, applying it on points $(s_k,C_i)$ with coefficients $z_kv_i$ shows that $H$ is positive definite on $\RR$. By Bochner's theorem and integrability, its Fourier transform is nonnegative at every frequency. Conversely, positive semidefinite shape Gram matrices on the right of \eqref{eq:fourier} give positive semidefinite product Gram matrices by Fourier inversion, using the weights $e^{-i\xi s_j}v_j$ at frequency $\xi$. Thus $a$ is admissible precisely when $M_{\nu+1/2}(br)$ is positive definite on $\SSPD_d$ for every $b\ge a$. This proves that admissibility persists as $\ell$ decreases. Continuity of each finite Gram matrix gives the closed right endpoint whenever the set is nonempty, and Theorem~\ref{thm:all} bounds that endpoint. For general covariance representations on $\HH^m\times\RR$, see \citet{Malyarenko2024}.

To bound the endpoint, suppose $f(r)=M_{\nu+1/2}(cr)$ is positive definite on real $\HH^m$ of curvature $-1$, $m\ge2$. Let $X,Y$ be independent uniform points on the sphere of radius $R$ about $o$. Applying Cauchy--Schwarz to the field at $o$ and its average over the sphere gives $f(R)^2\le\mathbb E f(d_H(X,Y))$, since $f(0)=1$. If $\Theta$ is the angle between the two directions and $h=\sin(\Theta/2)$, the hyperbolic cosine rule gives
\[
 r=d_H(X,Y)=2\arsinh(\sinh R\,h),\qquad 2R+2\log h-O(1)\le r\le2R
\]
for $R\ge1$ and $h>0$, with a uniform constant. The density of $\Theta$ is proportional to $\sin^{m-2}\Theta$, so $\mathbb E h^{-2c}<\infty$ if $2c<m-1$. The Bessel asymptotic $f(r)\sim C r^\nu e^{-cr}$ and continuity give $f(r)\le C'(1+r)^\nu e^{-cr}$ for all $r\ge0$. If $2c<m-1$, it follows that
\[
 \mathbb E f(d_H(X,Y))=O(R^\nu e^{-2cR}),\qquad
 f(R)^2\sim C^2 R^{2\nu}e^{-2cR}.
\]
As $\nu>0$, this contradicts the covariance inequality. Hence $2c\ge m-1$ is necessary.

In order two, the zero frequency in \eqref{eq:fourier} gives $m=2$ and $c=\sqrt2\,a$, so $\ell\le4\sqrt\nu$. For $d\ge3$, the shape space contains a copy of $\HH^{d-1}$ with distance $2\sqrt2\,d_H$. Indeed, represent hyperbolic space as $\mathrm{SO}_0(d-1,1)/\mathrm{SO}(d-1)$ and map the coset of $g$ to $gg^\top$. By equivariance under congruence, it suffices to compute distance from the origin along one axis. A point at distance $t$ has a representative with block $\left(\begin{smallmatrix}\cosh t&\sinh t\\\sinh t&\cosh t\end{smallmatrix}\right)$ and an identity block. The two nonconstant eigenvalues of $gg^\top$ are $e^{\pm2t}$, giving the stated distance. At zero frequency we therefore have $m=d-1$ and $c=2\sqrt2\,a$, which yields the bound in \eqref{eq:bounds}.

It remains to exhibit admissible scales in order two. Put $\mu=\nu+1/2$, $q=\nu+1$ and $F_c(r)=M_\mu(cr)$. For $c>1$, let $S_c(\lambda)=\int_0^\infty F_c(r)\sinh r\sin(\lambda r)\,dr$. By \eqref{eq:fourier} with $r=0$ and index $\mu$, the cosine transform of $F_c$ at $z$ equals $C_c(c^2+z^2)^{-q}$, $C_c>0$. Exponential decay extends this identity to $|\operatorname{Im}z|<c$. Evaluating at $z=\lambda+i$ gives
\[
 S_c(\lambda)=-C_c\,\operatorname{Im}\bigl[(c^2+(\lambda+i)^2)^{-q}\bigr].
\]
For $\lambda>0$ the argument of $c^2+(\lambda+i)^2$ is at most $\arcsin(1/c)$, by maximizing $2\lambda/(c^2-1+\lambda^2)$. With the principal branch this gives $S_c\ge0$ if $q\arcsin(1/c)\le\pi$. Sine inversion then expresses $F_c$ as the positive mixture
\[
 F_c(r)=\frac2\pi\int_0^\infty
 \frac{\sin(\lambda r)}{\lambda\sinh r}\,\lambda S_c(\lambda)\,d\lambda .
\]
The weight $\lambda S_c(\lambda)$ is $O(\lambda^2)$ at zero and $O(\lambda^{-2q})$ at infinity. The functions in the mixture are positive definite spherical functions on $\HH^3$ \citep[Sec.~4.2]{DaCosta2025}, with value one at $r=0$. Thus $F_c$ gives a covariance on $\HH^3$ and on its totally geodesic subspace $\HH^2$.

For order two, \eqref{eq:fourier} requires these shape covariances for all $c\ge\sqrt2\,a$. All satisfy the sufficient condition when $a$ is large enough. For $\nu=1/2$, $q=3/2$ and every $c>1$ satisfies it. Taking the pointwise limit at $c=1$ includes $\ell=\sqrt2$. The necessary bound for $d\ge8$ is strictly less than one at $\nu=1/2$, which gives the assertion for $e^{-D}$.
\end{proof}

\section{Covariances on restricted sets of inputs}

In applications, eigenvalues of the input matrices may be bounded in advance. For smoothness at least one, even four matrices with eigenvalues close to a common value can preclude large length-scales.

\begin{proposition}\label{prop:window}
For every $d\ge2$ and $0<m<M$, there are four matrices in $\{A:m\I\preceq A\preceq M\I\}$ such that for each $\nu\ge1$ their Gram matrix is indefinite for all sufficiently large $\ell$. Four is the smallest possible number of inputs.
\end{proposition}
\begin{proof}
In $\HH^2$, take the origin and three points at distance $R>0$ from it, with successive directions $120^\circ$ apart. The outer points are at mutual distance $L=2\arsinh((\sqrt3/2)\sinh R)>\sqrt3 R$, by strict concavity of $\arsinh$ on the positive half-line. With weights $(1,-1/3,-1/3,-1/3)$ the squared-distance quadratic form is $2L^2/3-2R^2>0$. In $\SSPD_2$ all distances acquire the factor $\sqrt2$, and the outer matrices have eigenvalues $e^{\pm R}$. Append identity blocks when $d>2$ and multiply each matrix by $\sqrt{mM}$. Choosing $0<R\le\tfrac12\log(M/m)$ places all eigenvalues in $[m,M]$ and preserves the distances. Equation~\eqref{eq:local} applies to this design for every $\nu\ge1$. Finally, any three-point metric embeds as a Euclidean triangle, on which every Mat\'ern covariance is valid.
\end{proof}

For example, take $d=2$, $R=\log 2$ and $[m,M]=[1/2,2]$ in this construction. With $\nu=3/2$ and $\ell=40$, write $g(r)=(1+\sqrt6\,r/40)\exp(-\sqrt6\,r/40)$. The normalized contrast $v=(-3,1,1,1)^\top/\sqrt{12}$ gives
\[
 v^\top K v=1-\tfrac32 g(R)+\tfrac12 g(L)\simeq-1.76353\times10^{-5}.
\]
Thus the proposed Gaussian process would assign a negative variance to this contrast of four observations. On any fixed design of distinct matrices, the Gram matrix tends to the identity as $\ell\downarrow0$. Gaussian process prediction, however, requires positive semidefiniteness also after new inputs are added to the design.

The geometry of the input set also gives positive cases. If all matrices share an eigenbasis, $D$ is Euclidean distance between their log-eigenvalue vectors in that basis, and every Mat\'ern smoothness and length-scale is admissible. For general matrix inputs, the distance $\|\log A-\log B\|_F$ gives the same guarantee by Euclidean embedding. To retain the affine-invariant geometry, one can instead use an intrinsic Mat\'ern covariance constructed from the Laplace--Beltrami operator \citep{Azangulov2024}. For the geodesic kernel in \eqref{eq:model}, Theorem~\ref{thm:fixed} leaves open the exact critical length-scale in order two and whether the admissible interval is nonempty for a given $d\ge3$ and $\nu>0$.

\end{document}